\documentclass[11pt]{amsart}
\makeatletter
\renewcommand{\@defaultbiblabelstyle}[1]{[#1]}
\makeatother
\usepackage[T1]{fontenc}
\usepackage{lmodern}
\usepackage{color}
\usepackage{amssymb}
\usepackage{amsmath}
\usepackage[hmargin=1.4in,vmargin=1.21in]{geometry}
\usepackage[hyperindex,breaklinks,colorlinks=true,
  linkcolor=blue,citecolor=blue,urlcolor=blue]{hyperref}
\usepackage{microtype}
\hypersetup{pdftitle={The stable capillary Bernstein theorem in R4+},
  pdfsubject={Stable capillary minimal immersions in the four-dimensional half-space}}
\newtheorem{theorem}{Theorem}
\newtheorem{proposition}[theorem]{Proposition}
\newtheorem{lemma}[theorem]{Lemma}
\newtheorem{corollary}[theorem]{Corollary}

\newcommand{\R}{\mathbb R}
\newcommand{\tr}{\operatorname{tr}}
\newcommand{\Ric}{\operatorname{Ric}}
\newcommand{\supp}{\operatorname{supp}}
\newcommand{\Div}{\operatorname{div}}
\newcommand{\eps}{\varepsilon}
\newcommand{\bangle}[1]{\left\langle #1 \right\rangle}
\title[The stable capillary Bernstein theorem in $\mathbb{R}^4_+$]
{The stable capillary Bernstein theorem in $\mathbb{R}^4_+$}

\author{Jia Li}
 \address{(J.L.)School of Mathematical Sciences\\
 		Xiamen University\\
 		361005, Xiamen, P.R. China}
 \email{lijiamath@stu.xmu.edu.cn}
 \author{Chenghang Lu}
\address{(C.L.)Albert-Ludwigs-Universit\"at Freiburg,
Mathematisches Institut, Ernst-Zermelo-Str.~1,
D-79104 Freiburg, Germany}
\email{chenghang.lu@math.uni-freiburg.de}
\thanks{C.L. is supported by  DFG,  through
IRTG 3132 (Grant No.~545046569).}
\author{Chao Xia}
\address{(C.X.) School of Mathematical Sciences,
Xiamen University, 361005, Xiamen, P.~R.~China}
\email{chaoxia@xmu.edu.cn}
\thanks{C.X. is supported by NSFC (Grant No. 12271449, 12671069, 12526203, 12526102) and the Natural Science Foundation of Fujian Province of China (Grant No. 2024J011008).}
\begin{document}
\begin{abstract}
We prove that any complete, connected, two-sided stable capillary minimal hypersurface in the Euclidean half-space $\R^4_+$ is flat for
any contact angle $\theta\in(0,\pi)$.
\end{abstract}
\maketitle

 \section{Introduction}
The classical Bernstein problem asks whether an entire minimal graph in
$\R^{n+1}$ must be an affine hyperplane.  The answer is affirmative for
$n\leq7$ and negative for $n\geq8$; the relevant works include those of
Bernstein, Fleming, De Giorgi, Almgren, Simons, and
Bombieri--De Giorgi--Giusti
\cite{Bernstein1927,Fleming1962,DeGiorgi1965,Almgren1966,Simons,BDGG}.
More generally, the stable Bernstein problem asks whether every complete
two-sided stable minimal hypersurface in $\R^{n+1}$ is flat. It was resolved
for $n=2$ independently by
do Carmo--Peng, Fischer-Colbrie--Schoen, and Pogorelov
\cite{doCarmoPeng,FischerColbrieSchoen,Pogorelov}. Under the intrinsic Euclidean
volume growth condition, Schoen--Simon--Yau \cite{SchoenSimonYau} proved this rigidity result for
$n\leq5$. With extrinsic Euclidean volume growth, Schoen--Simon
\cite{SchoenSimon} proved this result for $n\leq6$ for embeddings,
and Bellettini \cite{Bel23} for immersions. Later, it has been proved that the intrinsic and extrinsic Euclidean volume growth conditions are
equivalent \cite{FloritSimon} for stable minimal hypersurfaces. More recently, Chodosh--Li
\cite{ChodoshLiBernstein} proved that every complete two-sided stable minimal
hypersurface in $\R^4$ is flat, without any volume growth assumption.
Alternative proofs were subsequently given by Chodosh--Li \cite{ChodoshLi},
using warped $\mu$-bubbles, and by Catino--Mastrolia--Roncoroni
\cite{Catino-Mastrolia-Roncoroni}, using conformal Bakry--\'{E}mery geometry.
More recently, Cabr\'{e}--Catino--Mari--Mastrolia--Roncoroni
\cite{CabreEtAl} gave a proof based on sharp gradient estimates for the
Green kernel under spectral Ricci bounds, and Hong--Wang
\cite{HongWangRadial} gave a short proof using mixed radial volume comparison.
The volume growth method of \cite{ChodoshLi} was also developed further to
prove stable Bernstein theorems in $\R^5$ and $\R^6$ \cite{CLMS,Mazet}; see
also \cite{LiXia}. The $n=6$ case has been solved by Hong-Li-Wang \cite{HLW} using a Green function method.

The corresponding boundary case is that of capillary minimal hypersurfaces in \(\mathbb{R}^{n+1}_{+}\). A capillary minimal hypersurface is the critical point of the energy functional \(E(t)\) with respect to all compactly supported admissible variations, where \(E(t)\) is defined by
\[
E(t)=A(t)-\cos\theta\,W(t),
\]
where \(A(t)\) denotes the area and \(W(t)\) denotes the wetting area on the supporting hyperplane \(\partial\mathbb{R}^{n+1}_{+}\). A capillary minimal hypersurface is called stable if
the second variation of $E(t)$ is nonnegative. 

Bernstein theorem for capillary minimal graphs over $\R^{n}_+$ have been
 established in $n=2, 3, 4$, by following a more general result of Hong--Saturnino \cite{HongSaturnino} in $n=2$ (see also \cite{LiZhouZhu,MP21}), a classification of capillary minimal cones by Edelen--Li--Zhu \cite{EdelenLiZhu} and Wang--Zhang \cite{WangZhang} in $n=3,4$.
For $5\le n\le 7$, the corresponding statement holds under additional restrictions on the contact angle $\theta$; see \cite{LiZhouZhu,EdelenLiZhu,WangZhang}. It remains an open and challenging problem to determine whether these restrictions can be removed.

Stable Bernstein theorem for capillary minimal hypersurfaces in $\R^{3}_+$ has been established by Hong--Saturnino \cite{HongSaturnino} by using the  method of Fischer--Colbrie and Schoen \cite{FischerColbrieSchoen}.

Li-Zhou-Zhu \cite{LiZhouZhu} proved stable capillary Bernstein theorem in $\R^{n+1}_+$ for $3\leq n\leq 5$, provided intrinsic Euclidean volume growth condition and restricted angle range, following the method of Schoen-Simon-Yau \cite{SchoenSimonYau}. Recently,  Wang-Zhang \cite{WangZhang} developed Schoen-Simon regularity and compactness theory for stable capillary minimal hypersurfaces and apply it to stable capillary Bernstein theorem for any contact angle in $\R^{n+1}_+$ for $3\leq n\leq 4$ under embededness and extrinsic Euclidean volume growth condition. In dimension three,
the authors \cite{LLX} removed the volume growth assumption when $|\cot\theta|<4\Gamma(3/4)^2/\Gamma(1/4)^2$.

In this paper, we remove the restriction on the contact angle. 
\begin{theorem}\label{thm:main}
Let $M^3$ be a complete, connected, two-sided stable capillary minimal hypersurface in $\R^4_+$ with contact angle $\theta\in(0,\pi)$. Then $M$ is flat.
\end{theorem}
Combining Theorem~\ref{thm:main} with the standard point-picking and blow-up argument used in \cite[Theorems 1.2 and 1.3]{ChodoshLiBernstein} and with its capillary boundary version in \cite[Theorem 1.6]{HongSaturnino}, we obtain the following curvature estimate.

\begin{corollary}
\label{cor:local-curvature-estimate}
Let $(N^4, g)$ be a complete Riemannian manifold with smooth boundary. Assume that $N$ has sectional curvature
bounded above by $\Lambda$ and injectivity radius bounded below by $\tau$. 
 Let $M^3 \looparrowright N^4$ be a complete, two-sided stable capillary minimal proper immersion, then there exists a constant $C=C(\theta)$ such that 
\[
 \sup_{p\in M}|h|(p)\min\{1,d_M(p,\partial M\setminus \partial N),\tau,(\sqrt{\Lambda})^{-1}\}\leq C.
\]
\end{corollary}

\subsection*{Strategy of the proof}

The proof consists of two main parts. The first is to
establish the one-endedness of stable capillary minimal
hypersurfaces in $\R^4_+$ for all contact angles.
The second is to derive two scale-invariant $L^3$
estimates which together yield the desired rigidity
without any a priori volume growth assumption.

\medskip

\noindent
\textit{One-endedness.}
We follow the approach of Cao--Shen--Zhu
\cite{CaoShenZhu}. If $M$ has at least two ends,
there exists a nonconstant harmonic function $f$ of
finite Dirichlet energy satisfying $\partial_\mu f=0$
on $\partial M$. 

Because of the appearance of additional boundary term by classical argument, we write the stability inequality in divergence form. We consider a positive function
$u$ and a vector field $D$, and take the function $\sqrt{u}\,\eta$ into the stability inequality, whose boundary term is
\begin{equation*}
    \int_{\partial M}\eta^2
    \bigl(\bangle{D,\mu}-qu\bigr).
\end{equation*}
Therefore, the key is to choose $u$ and $D$ so that
$\bangle{D,\mu}=qu$ on $\partial M$ while retaining
sufficient control of the interior terms.

For this purpose, we use the symmetric tensor $P$
introduced in \cite[\S 3]{LLX}, which is defined by
\begin{equation*}
\begin{aligned}
    P={}-|\nabla f|^2h-h(\nabla f,\nabla f)g
       +df\otimes h(\nabla f,\cdot)
       +h(\nabla f,\cdot)\otimes df.
\end{aligned}
\end{equation*}
 It satisfies that $P\nabla f=0$
and
$$
    \frac{\cos\theta}{\sin^2\theta}
    \frac{\bangle{PY,\mu}}{|\nabla f|}
    =q|\nabla f|-\partial_\mu|\nabla f|,
$$  here
$Y=\nabla x_4=E_4^T$.
However, the divergence of this correction produces terms involving $h$ and $\nabla^2f$ that are difficult to control as the contact angle approaches $0$ or $\pi$.

To obtain more flexibility in the choice of the test
function, we introduce
$$
    \omega=\frac{|\nu-\cos\theta\,E_4|^2}{\sin^2\theta},
$$
and
\begin{equation*}
\begin{aligned}
    u&=F(\omega)|\nabla f|,\\
    D&=\alpha(\omega)\nabla|\nabla f|
    +\frac{\cos\theta}{\sin^2\theta}
    \beta(\omega)\frac{PY}{|\nabla f|}
    +\frac{\gamma(\omega)}{2}|\nabla f|\nabla\omega.
\end{aligned}
\end{equation*}

With suitable choices of the weights, we obtain
\begin{equation*}
    \int_{\{|\nabla f|>0\}}\eta^2
    \left(
        \frac{|\nabla^2f|^2}{|\nabla f|}
        +|h|^2|\nabla f|
    \right)
    \leq C_\theta\int_M|\nabla f||\nabla\eta|^2.
\end{equation*}
The underlying pointwise estimate holds on
$\{\omega\leq1\}$ for all contact angles and on
$\{\omega>1\}$ when $\cot^2\theta<9/2$.

To remove the angle restriction, we note that
the region $\{\omega>1\}$ can be excluded whenever
$\cot^2\theta\geq9/2$ by proving
\begin{equation*}
    \bangle{\nu,E_4}\geq\cos\theta
    \quad\text{on }M.
\end{equation*}

If there exists a function $G$ solving
$-\Delta G=\gamma|h|^2G$ with $G=0$ on $\partial M$, we can use the auxiliary function
\begin{equation*}
    v=\left(|\nabla G|^2+\frac32|h|^2G^2\right)^{1/2}
\end{equation*}

As a consequence, we obtain the improved Dirichlet
stability inequality
$$ \frac{29}{24}\int_M|h|^2\phi^2
    \leq\int_M|\nabla\phi|^2,
    \qquad \phi\in\mathcal D_0.$$
The improvement of the coefficient in this inequality is crucial for the comparison argument. In fact, for $\cot^2{\theta}\geq\frac{9}{2}$, we use the Jacobi equation for $\bangle{\nu,E_4}$ and the height function to construct $$
    w=\frac{\varphi^p}{1+x_4},$$
where $p>2$ and $\phi$ is a suitable concave function of $\bangle{\nu,E_4}$ on
$(-1,\cos\theta)$, extended by zero outside this
interval. For some $0<\gamma<29/24$, we have
$$(\Delta+\gamma|h|^2)w
    \geq\epsilon\left(
        \frac{|\nabla w|^2}{w}+w^3
    \right)
    \quad\text{on }\{w>0\}.$$
We test this inequality against approximations of $G$
and use the integrability of $|h|^3G$ to conclude
that $w\equiv0$. This gives the desired angle bound
and hence $\omega\leq1$ on $M$.

Together with the comparison
$|\nabla f|\leq CG_N$ and the logarithmic cutoff
functions associated with the Neumann potential $G_N$,
it forces $f$ to be constant, a contradiction.

\medskip
\noindent
\textit{Scale-invariant $L^3$ estimates.}
We establish the integral curvature estimate
\begin{equation*}
    \int_M|h|^3|\eta|^3
    \leq C_\theta\int_M|\nabla\eta|^3
\end{equation*}
and construct  cutoff functions
$\eta_j$ converging locally to $1$ with vanishing
$3$-energy. The boundary terms in these two estimates
require different treatments.

For the curvature estimate, the boundary identity
\begin{equation*}
    \frac12\partial_\mu|h|^2
    =2q|h|^2-\cot\theta\,\tr(h^3)
\end{equation*}
suggests the test function
$\sqrt{F(\omega)|h|}\,|\eta|^{3/2}$ and the auxiliary
vector field
\begin{equation*}
    D=\alpha(\omega)\nabla|h|
    -\beta(\omega)\frac{\cos\theta}{\sin^2\theta}
    \frac{\tr(h^3)}{|h|}Y
    +\frac{\gamma(\omega)}2|h|\nabla\omega.
\end{equation*}
We choose the weights to cancel the boundary term
and use a refined algebraic inequality to control
the mixed terms arising from the derivative of
$\tr(h^3)/|h|$ by the remainder
\begin{equation*}
    |\nabla h|^2-\frac53|\nabla|h||^2
\end{equation*}
in the refined Kato inequality.
Together with Simons' identity, this yields the
desired curvature estimate.

For the construction of cutoff functions, we follow
the level set approach of Chodosh--Li
\cite{ChodoshLiBernstein}.
Simple connectedness and one-endedness imply that
every sufficiently small regular level surface
$\Sigma_\tau=\{G_N=\tau\}$ is connected.

With the choice
\begin{equation*}
    u=|\nabla\log G_N|,\qquad
    D=\nabla u-\frac12u\nabla\log G_N,
\end{equation*}
we have $\bangle{D,\mu}-qu=\kappa u$, where $\kappa$
is the geodesic curvature of $\partial\Sigma_\tau$
in $\Sigma_\tau$. Thus the
Gauss--Bonnet formula implies that
\begin{equation*}
    \int_{\Sigma_\tau}K_{\Sigma_\tau}
    +\int_{\partial\Sigma_\tau}\kappa
    =2\pi\chi(\Sigma_\tau)\leq4\pi.
\end{equation*}
And this uniform topological
bound yields
\begin{equation*}
    \int_M|\nabla\eta_j|^3
    \leq\frac{C}{j^2}\longrightarrow0.
\end{equation*}
Combining the two estimates, we conclude that $h\equiv0$.

\medskip
\noindent\textbf{Organization of this paper.}
In Section~\ref{sec:pre}, we recall some preliminaries and construct
the Neumann potential $G_N$.
In Section~\ref{sec:ends}, we prove the one-endedness for all contact angles.
We prove Theorem~\ref{thm:main} in Section~\hyperref[prop:curvature]{4}.
The \hyperref[pf:dirichlet]{Appendix} contains the proofs of 
Lemma \ref{lem:local} and \eqref{eq:pointN} in Proposition \ref{prop:end}.

\medskip
\noindent\textbf{AI disclosure.} ChatGPT 6.3  Astra was used for proof exploration, literature search, and editing help. The authors verify the correctness of  all proofs and  take full responsibility for the paper.

\section{Preliminaries}\label{sec:pre}
In this section, we make some conventions throughout the paper.
Let $\R^4_+=\{x\in\R^4:x_4\geq0\}$ and $E_4=(0,0,0,1)$. Let $\bar{\nabla}$ and $\nabla$ denote the Levi-Civita connection of $\mathbb{R}^{4}$ and $M$, respectively.  Let $M^{3}$ be a complete noncompact two-sided stable capillary minimal hypersurface in $\R^{4}_{+}$. By lifting to the universal cover, we always assume that $M$ is simply connected. Denote by $\nu$ a unit normal vector field of $M$ and by $\mu$ the outward unit conormal vector field along $\partial M$.
Choose the unit conormal vector field $\bar\nu$ of $\partial M$ in $\partial\R^4_+$ so that
$\langle\mu,\bar\nu\rangle=\cos\theta$
along $\partial M$. Under this convention, we have
\[
 \mu=-\sin\theta\,E_4+\cos\theta\,\bar\nu,\qquad
 \nu=\cos\theta\,E_4+\sin\theta\,\bar\nu .
\]

For any tangent vector fields $U,V$ on $M$, the second fundamental form $h$ and the mean curvature $H$ of $M$ in $\mathbb{R}^4_+$ are defined by
\begin{equation*}
    h(U,V)=\bangle{\bar\nabla_U\nu,V},
    \qquad H=\tr_g h.
\end{equation*}
For $U,V\in T\partial M$, we define
\[
 h^{\partial M}(U,V)=\bangle{\nabla_U\mu,V},\qquad
 H^{\partial M}=\tr_{g_{\partial M}}h^{\partial M}.
\]
In particular, $\mu$ is a principal direction of $h$ along $\partial M$, as in \cite[Proposition~2.1]{WangXia}.  
We identify $h$ with the endomorphism $U\mapsto\bar\nabla_U\nu$.
For the immersion $X:M\to\R^4_+$, we set
\[
 x_4=\bangle{X,E_4},\qquad Y=E_4^T=\nabla x_4.
\]
Since $H=0$ and $\bar\nabla E_4=0$, the Gauss and Codazzi equations give
\begin{equation}\label{eq:basic}
 \begin{gathered}
 \Ric_M=-h^2,\qquad \Div h=0,\qquad |Y|^2=1-\bangle{\nu,E_4}^2,\\
 \nabla Y=-\bangle{\nu,E_4}h,\qquad \nabla\bangle{\nu,E_4}=hY,\\
 \Delta x_4=\Div Y=0,\qquad
 \Delta\bangle{\nu,E_4}=\Div(hY)=-|h|^2\bangle{\nu,E_4}.
 \end{gathered}
\end{equation}
Since the principal curvatures satisfy $\lambda_1+\lambda_2+\lambda_3=0$,
for distinct $i,j,k$ we have
\[
 2|h|^2-3\lambda_i^2=(\lambda_j-\lambda_k)^2\geq0.
\]
Hence $h^2\leq\tfrac23|h|^2g$. The same estimate holds for any
trace-free symmetric $2$-tensor on $M$, in particular for the Hessian
of a harmonic function.

Taking the tangential trace and
using $\tr_{T\partial M}h=-h(\mu,\mu)$ gives
\begin{equation}\label{eq:bdry}
 h^{\partial M}=\cot\theta\,h|_{T\partial M},\qquad
 q:=\cot\theta\,h(\mu,\mu)=-H^{\partial M}.
\end{equation}
Let $X_{t}:(-\epsilon,\epsilon)\times M\to \R^{n+1}_{+}$ be a family of admissible compactly supported variation, whose variational vector field is $Z$ at $t=0$. Let $\phi=\bangle{Z,\nu}$, the first variation formula (see \cite{Souam1997}) of $E(t)$ is
\begin{align*}
    E^{\prime}(0)=\int_{M}H\phi dA+\int_{\partial M}\langle{Z,\mu-\cos{\theta}\bar{\nu}}\rangle ds.
\end{align*}
Thus the critical points are precisely the minimal hypersurfaces
that meet the supporting hyperplane at a constant contact angle
$\theta\in(0,\pi)$. For a capillary minimal hypersurface in $\R^{n+1}_{+}$, the second variation formula of $E(t)$ is
\begin{align*}
    E^{\prime\prime}(0)=-\int_{M}\left(\Delta \phi+|h|^2\phi\right)\phi dA+\int_{\partial M}\left(\frac{\partial \phi}{\partial\mu}-q\phi\right)\phi ds,
\end{align*}

Hence the stability inequality takes the form
\begin{equation}\label{eq:stability}
 \int_M |h|^2\phi^2+\int_{\partial M}q\phi^2
 \leq\int_M|\nabla\phi|^2
\end{equation}
for every compactly supported Lipschitz function $\phi$ on $M$. 
 
We argue by contradiction that $M$ is nonflat, we can obtain the following lemma.

\begin{lemma}\label{lem:model}
Suppose that there exists a complete, two-sided nonflat, stable capillary minimal hypersurface in $\R^4_+$ with contact angle $\theta$. Then there exists such a hypersurface $M$ which is simply connected and satisfies
\begin{equation}\label{eq:model}
    |h|(o)=1,\qquad |h|\leq 2\quad\text{on }M
\end{equation}
for some $o\in M$. Moreover, $M$ admits interior and boundary graphical representations of uniform size with uniform bounds on derivatives of every order.
\end{lemma}
\begin{proof}
By rescaling, we may assume that $|h|(p)=1$. We can choose $o_R$ with
\[
 (2R-d(p,o_R))|h|(o_R)
 =\max_{\overline B_{2R}(p)}(2R-d(p,\cdot))|h|\geq2R .
\]
Thus
\[
 d(x,o_R)|h|(o_R)\leq R
 \quad\Longrightarrow\quad
 2R-d(p,x)\geq\tfrac12(2R-d(p,o_R))
 \quad\Longrightarrow\quad |h|(x)\leq2|h|(o_R).
\]
By interior stability and \cite[Theorem 1.2]{ChodoshLiBernstein}, there exists a constant $C_{0}$,
\begin{equation}\label{eq:interior}
 |h|(x)d(x,\partial M)\leq C_{0}.
\end{equation}
After dilation by $|h|(o_R)$ and a horizontal translation we have
\[
 |h|(o_R)=1,\quad \sup_{B_R(o_R)}|h|\leq2,\quad
 |X(o_R)|=x_4(o_R)\leq d(o_R,\partial M)\leq C_{0} .
\]
For each $x\in\partial M$, let $\pi_x$ denote the orthogonal projection onto the hyperplane.
Since $|h|\leq 2$ and
$\bangle{\nu(x),\bar\nu(x)}=\sin\theta$, we have
\begin{equation*}
    \bangle{\nu(z),\bar\nu(x)}
    \geq \sin\theta-2d(x,z)
    \geq \frac12\sin\theta
\end{equation*}
for all $z\in B_{\sin\theta/4}(x)$. Consequently, the differential of $\pi_x$ satisfies
\begin{equation*}
    |(d\pi_x)_z\xi|
    \geq \frac12\sin\theta\,|\xi|,
    \qquad \xi\in T_zM.
\end{equation*}
Since $\pi_x$ preserves height, based on the above estimate and completeness, we lift the radial segments of length $\sin^2\theta/16$ emanating from $\pi_x(x)$. By the uniqueness, we can obtain a graph which contains an intrinsic geodesic ball of uniform radius centered in $x$. The graph function $z$ satisfies
\begin{equation*}
    \Div\frac{Dz}{\sqrt{1+|Dz|^2}}=0,\qquad
    -\frac{z_4}{\sqrt{1+|Dz|^2}}=\cos\theta
    \quad\text{on }\{x_4=0\}.
\end{equation*}
According to the slope and curvature bounds, we obtain uniform $C^2$ bounds of $z$. In view of the uniform obliqueness of the boundary condition, we have uniform $C^k$ bounds on smaller charts for all $k\geq2$ by standard elliptic estimates. For interior points, we can argue similarly by using graphs over tangent hyperplanes.

It follows that every sufficiently small geodesic ball can be covered by a uniformly bounded number of balls of half its radius.
We iterate this argument along minimizing curves to obtain a uniform covering bound for each $B_s(o_R)$.
By a diagonal argument, we obtain smooth pointed convergence
of the immersions to a complete immersion satisfying
\eqref{eq:model}.
The boundary persists by \eqref{eq:interior}. The angle and
\eqref{eq:stability} pass to the limit. The maximum principle gives
\[
 \Delta x_4=0,\qquad \partial_\mu x_4=-\sin\theta
 \quad\Longrightarrow\quad x_4>0\ \text{in }\mathring M .
\]

Finally, on the universal cover $\pi:\widetilde M\to M$, take
$\psi\in C_c^\infty(\widetilde M)$ and set
\[
 \phi(x)=\left(\sum_{\pi(z)=x}\psi(z)^2\right)^{1/2},\qquad
 |\nabla\phi|^2(x)\leq\sum_{\pi(z)=x}|\nabla\psi|^2(z).
\]
Testing \eqref{eq:stability} with $\phi$ gives stability on
$\widetilde M$.
\end{proof}

Next, we mainly deal with this manifold as in Lemma~\ref{lem:model} and deduce a contradiction.
We note that $\inf_{x\in M}|B_1(x)|>0$, so every unbounded component
outside a compact domain has infinite volume.

\begin{lemma}\label{lem:potential}
There is a positive function $G_N$ on $M$ tending uniformly to zero at
infinity such that
\[
 -\Delta G_N=\rho,\qquad \partial_\mu G_N=0,\qquad
 \int_M\rho=1 ,
\]
where $\rho\geq0$ is smooth and supported in a small interior ball.
There are smooth compactly supported functions $0\leq\eta_j\leq1$,
equal to one eventually on every compact set, such that
\begin{equation}\label{eq:cut}
 \int_M G_N\left(|\nabla\eta_j|^2+|\Delta\eta_j|^{3/2}\right)
 \leq Cj^{-1/2} .
\end{equation}
Assume that $f\in L^6(M)$ is harmonic outside a compact set of $M$, with homogeneous
Dirichlet or Neumann conditiob. Then outside a larger compact set, we have the following estimate holds: 
\begin{equation}\label{eq:comparison}
 |f|+|\nabla f|\leq C_f G_N .
\end{equation}
\end{lemma}

\begin{proof}
For nonnegative function $\zeta\in C_c^1(M)$, by divergence theorem, we have
\[
 \sin\theta\int_{\partial M}\zeta
 =-\int_M\bangle{Y,\nabla\zeta}\leq\int_M|\nabla\zeta|.
\]
Apply the Michael--Simon inequality \cite{MichaelSimon}, then 
\[
 \left(\int_M\zeta^{3/2}\right)^{2/3}
 \leq C\left(\int_M|\nabla\zeta|+\int_{\partial M}\zeta\right)
 \leq C_\theta\int_M|\nabla\zeta|.
\]
Taking $\zeta=|\phi|^4$ and applying Cauchy's inequality gives
\begin{equation}\label{eq:sob}
 \left(\int_M|\phi|^6\right)^{1/3}\leq C_\theta\int_M|\nabla\phi|^2 .
\end{equation}
Let $\mathcal D,\mathcal D_0$ be the completions of $C_c^\infty(M)$
and $C_c^\infty(\mathring M)$ in $(\int_M|\nabla\phi|^2)^{1/2}$.
Both embed in $L^6(M)$.
Choose $\rho$ as above. By Riesz representation theorem,
\[
 G_N\in\mathcal D,\qquad
 \int_M\bangle{\nabla G_N,\nabla\phi}=\int_M\rho\phi
 \quad(\phi\in\mathcal D).
\]
Testing with the negative part, then applying the maximum principle and the boundary point lemma, gives $G_N>0$ on $M$.

For $f$ as in the statement the uniform charts give, near infinity,
\[
 \sup_{B_s(x)}(|f|+|\nabla f|)
 \leq C\left(\int_{B_{2s}(x)}|f|^6\right)^{1/6}\longrightarrow0
\]
for some fixed $s>0$. This also applies to $G_N$.
Exterior comparison gives $|f|\leq C_f G_N$. By the local gradient estimates and Harnack's inequality, we obtain \eqref{eq:comparison}.

In particular, we apply \eqref{eq:comparison} to $G_N$, so we have $\sup_M|\nabla\log G_N|<\infty$. Choose a nondecreasing smooth function $\chi$ with $\chi=0$ on $(-\infty,-2]$ and $\chi=1$ on $[-1,\infty)$, and set
\[
 \eta_j=\chi(j^{-1}\log G_N),\qquad
 \supp\nabla\eta_j\subset\{e^{-2j}\leq G_N\leq e^{-j}\}.
\]
For small regular $\tau$, we know $\int_{\{G_N=\tau\}}|\nabla G_N|=\int_M\rho=1$, hence for large $j$,
\[
 \int_{\{e^{-2j}<G_N<e^{-j}\}}G_N|\nabla\log G_N|^2
 =\int_{e^{-2j}}^{e^{-j}}\frac{d\tau}\tau=j .
\]
In this domain, $\Delta\log G_N=-|\nabla\log G_N|^2$, so
\begin{equation}\label{eq:cutder}
 |\nabla\eta_j|^2+\frac{|\Delta\eta_j|}{j}
 \leq \frac C{j^2}|\nabla\log G_N|^2 .
\end{equation}
Combined with $\sup_M|\nabla\log G_N|<\infty$ and integration gives \eqref{eq:cut}.
\end{proof}

Let $u>0$ be smooth on $M$. For $\eta\in C_c^\infty(M)$,
we take $\phi=\sqrt{u}\,\eta$ in \eqref{eq:stability}.
To handle the boundary term, we introduce a $C^1$ tangent vector
field $D$ on $M$ and set
\[
 \mathcal E(u,D)=|h|^2u+\Div D-\frac{|\nabla u|^2}{4u}.
\]
We integrate $\eta^2\Div D$ by parts and obtain
\begin{equation}\label{eq:flux}
 \int_M\eta^2\mathcal E(u,D)
 \leq\int_M u|\nabla\eta|^2
 +\int_M\eta\bangle{\nabla u-2D,\nabla\eta}
 +\int_{\partial M}\eta^2\bigl(\bangle{D,\mu}-qu\bigr).
\end{equation}
The boundary integral vanishes if $\bangle{D,\mu}=qu$ on $\partial M$.

If $u\geq0$ and $D$ is defined only on $\{u>0\}$, the same argument
gives \eqref{eq:flux} for $\eta\in C_c^\infty(\{u>0\})$.
Let $\sigma$ be a smooth tensor field on $M$ such that
$C^{-1}|\sigma|\leq u\leq C|\sigma|$.
On $\{u>0\}=\{|\sigma|>0\}$, we assume that for some $a<1$,
\[
 \bigl|\nabla|\sigma|\bigr|^2\leq a|\nabla\sigma|^2+C|\sigma|^2,
 \qquad |\nabla u|+|D|\leq C(|\nabla\sigma|+|\sigma|).
\]

Since $|\Delta\sigma|$ is locally bounded, we have
\[
 \frac{(1-a)|\nabla\sigma|^2}{\sqrt{|\sigma|^2+\eps^2}}
 \leq\Delta\sqrt{|\sigma|^2+\eps^2}+C,\qquad
 \left|\nabla\sqrt{|\sigma|^2+\eps^2}\right|\leq|\nabla\sigma|
\]
on $\supp\eta$, with $C$ independent of $\eps>0$.
We multiply the first inequality by $\eta^2$ and integrate by parts.
By monotone convergence as $\eps\downarrow0$, we obtain
\[
 (1-a)\int_{\{|\sigma|>0\}}\eta^2\frac{|\nabla\sigma|^2}{|\sigma|}
 \leq C\int_M\eta^2+2\int_M|\eta|\,|\nabla\eta|\,|\nabla\sigma|
 +\int_{\partial M}\eta^2|\nabla\sigma|<\infty .
\]
In \eqref{eq:flux}, we replace $\eta$ by
$\eta\min\{1,(|\sigma|/\eps-1)_+\}$. Since $u\leq C|\sigma|$, we have
\[
 \int_M u\eta^2\left|\nabla\min\{1,(|\sigma|/\eps-1)_+\}\right|^2
 \leq C\int_{\{\eps<|\sigma|<2\eps\}}\eta^2
 \frac{|\nabla\sigma|^2}{|\sigma|}\longrightarrow0
 \quad\text{as }\eps\downarrow0 .
\]
Thus \eqref{eq:flux} holds on $\{|\sigma|>0\}$ if the negative part of $\mathcal E(u,D)$
is locally integrable and the boundary integrand is locally bounded.

For $\sigma=\nabla f$ with $\Delta f=0$, the trace-free estimate
above gives $|\nabla|\nabla f||^2=|\nabla^2 f(\nabla f/|\nabla f|,\cdot)|^2
\leq\tfrac23|\nabla^2 f|^2$ wherever $\nabla f\ne0$, so $a=2/3$ works. For the second fundamental form,
we use Simons' identity and the refined Kato inequality \cite{SchoenSimonYau},
\begin{equation}\label{eq:simons}
 \tfrac12\Delta |h|^2=|\nabla h|^2-|h|^4,\qquad
 \bigl|\nabla|h|\bigr|^2\leq\tfrac35|\nabla h|^2 .
\end{equation}
The proof of Proposition~\ref{prop:curvature} also gives the second inequality.

\section{One-endedness}\label{sec:ends}

\begin{proposition}\label{prop:end}
Let $M^3$ be a complete two-sided stable capillary minimal hypersurface
in $\R^4_+$ with constant contact angle $\theta\in(0,\pi)$. Then $M$
has only one end.
\end{proposition}

We choose the unit normal $\nu$ so that $\cos\theta\geq0$.
For $\cot^2\theta\geq9/2$, we first prove that
\[
 \bangle{\nu,E_4}\geq\cos\theta\quad\text{on }M.
\]
For this we need a positive Dirichlet potential $G$ with
$\int_M |h|^3G<\infty$.

\begin{lemma}\label{lem:local}
Let $\Omega\subset M$ be relatively open. Suppose that
\[
 -\Delta G=\gamma |h|^2G,\quad G>0
 \quad\text{in }\Omega\cap\mathring M,\qquad
 G=0\quad\text{on }\Omega\cap\partial M,
\]
where $\gamma$ is smooth and $0\leq\gamma\leq29/24$.
Let $v=(|\nabla G|^2+\tfrac32 G^2|h|^2)^{1/2}$.
Then for every $\eta\in\operatorname{Lip}_c(\Omega)$, we have
\begin{equation}\label{eq:local}
 \int_\Omega |h|^3G\eta^2\leq C_1\int_\Omega v|\nabla\eta|^2,
\end{equation}
where $C_1$ is independent of $\gamma$.
\end{lemma}

Since $G=\Delta G=0$ on $\Omega\cap\partial M$, by \eqref{eq:bdry} we have
\[
 \nabla^2G(\mu,\mu)=-H^{\partial M}\partial_\mu G=q\partial_\mu G,
 \qquad
 \tfrac12\partial_\mu v^2=(\partial_\mu G)\nabla^2G(\mu,\mu)=qv^2.
\]
The proof of \eqref{eq:local} is given in the \hyperref[pf:dirichlet]{Appendix}.
We now apply it to construct a potential function.

\begin{lemma}\label{lem:dir}
For every $0<\gamma<29/24$, there exists a positive
solution $G$ of the Dirichlet problem
\begin{equation*}
    \begin{cases}
        -\Delta G=\gamma |h|^2G+\rho
        &\text{in } M,\\
        G=0 &\text{on } \partial M,
    \end{cases}
\end{equation*}
satisfying
$
    \int_M |h|^3G<\infty.
$
Moreover, for any sequence of smooth compactly supported
cutoff functions $0\leq\tau_i\uparrow 1$ such that
$\tau_i\equiv 1$ on every fixed compact subset of $M$
for all sufficiently large $i$, the corresponding
solutions $G_i\in\mathcal D_0$ of
\begin{equation*}
    -\Delta G_i=\gamma\tau_i|h|^2G_i+\rho
    \quad\text{in }M
\end{equation*}
satisfy $G_i\uparrow G$ as $i\to\infty$.
\end{lemma}
\begin{proof}
Let $\tau\in C_c^\infty(M)$ satisfy $0\leq\tau\leq1$
and $\tau|h|^2\not\equiv0$.
By \eqref{eq:sob} and the local Rellich compactness theorem,
the infimum
\begin{equation*}
    \lambda=\inf_{\substack{\psi\in\mathcal D_0\\
    \int_M\tau|h|^2\psi^2=1}}
    \int_M|\nabla \psi|^2
\end{equation*}
is attained by a nonnegative minimizer $\psi$.
The Euler--Lagrange equation and the strong maximum
principle yield
\begin{equation*}
    -\Delta \psi=\lambda\tau|h|^2\psi
    \quad\text{and}\quad \psi>0\quad\text{in }\mathring M.
\end{equation*}
It follows from \eqref{eq:comparison} and \eqref{eq:model} that
\begin{equation*}
    |\nabla \psi|+|h|\psi\leq C_\tau G_N.
\end{equation*}
Suppose that $\lambda\leq29/24$.
Applying \eqref{eq:local} with the cutoff function $\eta_j$,
we obtain
\begin{equation*}
    \int_M |h|^3\psi\eta_j^2
    \leq C_\tau\int_M G_N|\nabla\eta_j|^2
    \longrightarrow 0
\end{equation*}
as $j\to\infty$.
Since $\eta_j\to1$ pointwise, Fatou's lemma yields
$\int_M|h|^3\psi=0$, contradicting the positivity of $\psi$
and the nonflatness of $M$.
Hence $\lambda>29/24$.
Letting $\tau\uparrow1$ in the corresponding variational
inequality and applying the monotone convergence theorem,
we deduce that
\begin{equation}\label{eq:gap}
    \frac{29}{24}\int_M |h|^2\phi^2
    \leq\int_M|\nabla\phi|^2
    \quad\text{for all }\phi\in\mathcal D_0.
\end{equation}

We now fix $0<\gamma<29/24$.
By \eqref{eq:gap}, the operators
$-\Delta-\gamma\tau_i|h|^2$ are uniformly coercive on
$\mathcal D_0$.
Indeed, for every $\phi\in\mathcal D_0$, we have
\begin{equation*}
    \int_M\left(
        |\nabla\phi|^2-\gamma\tau_i|h|^2\phi^2
    \right)
    \geq
    \left(1-\frac{24\gamma}{29}\right)
    \int_M|\nabla\phi|^2.
\end{equation*}
The Lax--Milgram theorem therefore guarantees the existence
of a unique weak solution $G_i\in\mathcal D_0$ of
\begin{equation*}
    -\Delta G_i=\gamma\tau_i|h|^2G_i+\rho
    \quad\text{in }M.
\end{equation*}
Testing the equation with $G_i$ and using
\eqref{eq:sob}, we obtain the uniform bound
\begin{equation*}
    \int_M\bigl(|\nabla G_i|^2+G_i^6\bigr)\leq C.
\end{equation*}
Moreover, testing the equations with the negative parts
of $G_i$ and $G_{i+1}-G_i$, respectively, and using
the strong maximum principle, we infer that
\begin{equation*}
    0<G_i\leq G_{i+1}\quad\text{in }M.
\end{equation*}
Consequently, standard elliptic regularity and monotonicity
imply that $G_i$ converges in $C^\infty_{\mathrm{loc}}(M)$
to a positive solution $G$ of
\begin{equation*}
    -\Delta G=\gamma|h|^2G+\rho
    \quad\text{in }M,\qquad
    G=0\quad\text{on }\partial M.
\end{equation*}

Since $|h|^3G$ is locally integrable, it remains to estimate its
integral outside a compact neighborhood of $\supp\rho$.
We choose $0\leq\zeta\leq1$ such that $1-\zeta\in C_c^\infty(M)$
and $\zeta=0$ near $\supp\rho$.
For each fixed $i$, $G_i$ is harmonic outside a compact set.
By \eqref{eq:comparison} and \eqref{eq:model}, we have
$|\nabla G_i|+|h|G_i\leq C_iG_N$ on $\supp\nabla\eta_j$
for all sufficiently large $j$.
We apply \eqref{eq:local} to $G_i$ on $M\setminus\supp\rho$
with $\eta=\zeta\eta_j$. By \eqref{eq:cut}, we obtain
\[
 \int_M |h|^3G_i\zeta^2\eta_j^2
 \leq C\int_M (|\nabla G_i|+|h|G_i)|\nabla\zeta|^2
 +C_i j^{-1/2}.
\]
We let $j\to\infty$ first and then $i\to\infty$.
Since $G_i\to G$ in $C^1_{\mathrm{loc}}(M)$ and $\supp\nabla\zeta$
is compact, by Fatou's lemma we obtain
\[
 \int_M |h|^3G\zeta^2
 \leq C\int_M (|\nabla G|+|h|G)|\nabla\zeta|^2<\infty.
\]
Since $\zeta=1$ outside a compact set, $\int_M |h|^3G<\infty$.
\end{proof}

\begin{lemma}\label{lem:normal}
If $\cot^2\theta\geq9/2$, then
$\bangle{\nu,E_4}\geq\cos\theta$ on $M$.
\end{lemma}

\begin{proof}
On the interval $(-1,\cos\theta)$, we consider the differential operator and the function
\begin{equation*}
    \mathcal L \varphi=(1-t^2)\varphi''-\frac32t\varphi',
    \qquad
    y(t)=\left(\frac{1-t}{2}\right)^{1/4}.
\end{equation*}
Motivated by the identity
\begin{equation*}
    \mathcal L(1\pm t)^{1/4}
    =-\frac3{16}(1\pm t)^{1/4},
\end{equation*}
we define
\begin{equation*}
    \varphi(t)=(1+t)^{1/4}
    \bigl(y+y^2-y(\cos\theta)-y(\cos\theta)^2\bigr).
\end{equation*}
Clearly, $\varphi$ is positive on $(-1,\cos\theta)$ and
vanishes at both endpoints.
Moreover, since both factors are positive and concave
with derivatives of opposite signs, we have $\varphi''<0$.

Since $\cos\theta\geq3/\sqrt{11}$, we have
\begin{equation*}
    y(\cos\theta)^2<\frac7{32},\qquad
    y(\cos\theta)<\frac{15}{32},\qquad
    y(\cos\theta)+y(\cos\theta)^2<\frac{11}{16}.
\end{equation*}
A direct computation then yields
\begin{align*}
    \frac{32(\mathcal L+29/32)\varphi}{(1+t)^{1/4}}
    &=13y-y^2+\frac4{y^2}
    -23\bigl(y(\cos\theta)+y(\cos\theta)^2\bigr)\\
    &\geq13y-y^2+\frac4{y^2}
    -23\cdot\frac{11}{16}\\
    &=(1+2y)\left(\frac94-\frac2y\right)^2
    +\frac{1-y}{8}+\frac{(1-y)^3}{y}>0.
\end{align*}
Since the last expression is uniformly positive on
$[y(\cos\theta),1]$ and $\varphi/(1+t)^{1/4}$ is bounded,
it follows that we may choose $p>2$ and $0<\gamma<29/24$
sufficiently close to $2$ and $29/24$, respectively,
such that
\begin{equation*}
    \frac23\mathcal L \varphi+\frac{\gamma}{p}\varphi\geq0.
\end{equation*}

Extending $\varphi$ by zero outside $(-1,\cos\theta)$, we continue
to denote $\varphi(\bangle{\nu,E_4})$ by $\varphi$.
By \eqref{eq:basic} and the principal curvature estimate of
Section~\ref{sec:pre},
\[
 |\nabla\bangle{\nu,E_4}|^2=|hY|^2
 \leq\tfrac23|h|^2|Y|^2
 =\tfrac23\bigl(1-\bangle{\nu,E_4}^2\bigr)|h|^2 .
\]
Since $\varphi''<0$ on $(-1,\cos\theta)$, the chain rule gives
on $\{\varphi>0\}$
\begin{align*}
 \Delta\varphi
 &=\varphi''|hY|^2-\bangle{\nu,E_4}\varphi'|h|^2\\
 &\geq |h|^2\left[\tfrac23\bigl(1-\bangle{\nu,E_4}^2\bigr)\varphi''
 -\bangle{\nu,E_4}\varphi'\right]\\
 &=\tfrac23|h|^2\mathcal L\varphi
 \geq-\frac{\gamma}{p}|h|^2\varphi .
\end{align*}
Moreover, since $p>2$ and $\bangle{\nu,E_4}<\cos\theta$ on this set,
\[
 \varphi^{2p}\leq C\varphi^4
 \leq C\bigl(1+\bangle{\nu,E_4}\bigr)
 \leq C_\theta\bigl(1-\bangle{\nu,E_4}^2\bigr)
 =C_\theta|Y|^2 .
\]

We now set $w=\varphi^p/(1+x_4)$.
Using the harmonicity of $x_4$, we compute on
$\{w>0\}$ that
\begin{align*}
    \frac{\Delta w}{w}-p\frac{\Delta \varphi}{\varphi}
    &=|\nabla\log w|^2+|\nabla\log(1+x_4)|^2\\
    &\quad-\frac1p
    |\nabla\log w+\nabla\log(1+x_4)|^2\\
    &\geq\left(1-\frac2p\right)
    \left(|\nabla\log w|^2
    +|\nabla\log(1+x_4)|^2\right)\\
    &\geq \epsilon\left(|\nabla\log w|^2+w^2\right)
\end{align*}
for some $\epsilon>0$, where the last inequality follows from
$p>2$ and
\begin{equation*}
    |\nabla\log(1+x_4)|^2
    =\frac{|Y|^2}{(1+x_4)^2}
    \geq C_\theta^{-1}w^2.
\end{equation*}
Combining this with the preceding estimate for
$\Delta \varphi$, we conclude that
\begin{equation*}
    (\Delta+\gamma|h|^2)w
    \geq \epsilon\left(\frac{|\nabla w|^2}{w}+w^3\right)
    \quad\text{on }\{w>0\}.
\end{equation*}

To prove that $w\equiv0$, we use the Dirichlet potentials $G_i$
of Lemma~\ref{lem:dir}.
On $\{w>0\}$, Young's inequality and $0\leq\eta_j,\tau_i\leq1$ give
\begin{align*}
 4\eta_j|\bangle{\nabla w,\nabla\eta_j}|
 &\leq \epsilon\eta_j^2\frac{|\nabla w|^2}{w}
 +Cw|\nabla\eta_j|^2,\\
 2w\eta_j|\Delta\eta_j|+\gamma(1-\tau_i)|h|^2w\eta_j^2
 &\leq \tfrac{\epsilon}{2}w^3\eta_j^2
 +C\bigl(|\Delta\eta_j|^{3/2}+(1-\tau_i)|h|^3\bigr).
\end{align*}
Since $w$ is bounded, the inequality for $\Delta w$ gives
\[
 (\Delta+\gamma\tau_i|h|^2)(w\eta_j^2)
 \geq \tfrac{\epsilon}{2}w^3\eta_j^2
 -C\bigl(|\nabla\eta_j|^2+|\Delta\eta_j|^{3/2}+(1-\tau_i)|h|^3\bigr).
\]

We choose a regular value $\delta>0$ of $w$ so that
$\{w>\delta\}$ has smooth boundary.
Since $w=0$ on $\partial M$, we have
$\partial\{w>\delta\}=\{w=\delta\}\subset\mathring M$.
By Green's formula and the equation for $G_i$, we obtain
\begin{align*}
 &\int_{\{w>\delta\}}G_i(\Delta+\gamma\tau_i|h|^2)
 \bigl((w-\delta)\eta_j^2\bigr)
 +\int_{\{w>\delta\}}\rho(w-\delta)\eta_j^2\\
 &\qquad=-\int_{\{w=\delta\}}G_i|\nabla w|\eta_j^2\leq0.
\end{align*}
For fixed $i,j$, since $\eta_j$ has compact support,
\[
 \delta\int_{\{w>\delta\}}G_i
 \bigl|(\Delta+\gamma\tau_i|h|^2)\eta_j^2\bigr|
 \leq C_{i,j}\delta\longrightarrow0.
\]
We let $\delta\downarrow0$ through regular values of $w$.
By $G_i\leq G$, \eqref{eq:comparison} and \eqref{eq:cut}, we obtain
\begin{align*}
 \frac{\epsilon}{2}\int_M G_iw^3\eta_j^2+\int_M\rho w\eta_j^2
 &\leq C\int_M(1-\tau_i)|h|^3G_i
 +C\int_M G_i\bigl(|\nabla\eta_j|^2+|\Delta\eta_j|^{3/2}\bigr)\\
 &\leq C\int_M(1-\tau_i)|h|^3G+C_i j^{-1/2}.
\end{align*}
For each fixed $i$, we let $j\to\infty$. By Fatou's lemma, we obtain
\[
 \frac{\epsilon}{2}\int_M G_iw^3+\int_M\rho w
 \leq C\int_M(1-\tau_i)|h|^3G.
\]
Since $\int_M|h|^3G<\infty$ by Lemma~\ref{lem:dir},
we may let $i\to\infty$ and apply the monotone and
dominated convergence theorems to obtain
\begin{equation*}
    \frac{\epsilon}{2}\int_M Gw^3+\int_M\rho w=0.
\end{equation*}
The positivity of $G$ implies that $w\equiv0$.
Hence $\bangle{\nu,E_4}$ takes no values in
$(-1,\cos\theta)$.
Since $M$ is connected and
$\bangle{\nu,E_4}=\cos\theta$ on $\partial M$,
we conclude that
\begin{equation*}
    \bangle{\nu,E_4}\geq\cos\theta
    \quad\text{on }M,
\end{equation*}
as desired.
\end{proof}



\begin{proof}[Proof of Proposition~\ref{prop:end}]
Suppose that $M$ has more than one end. We can choose a smooth compact
domain $K\subset M$ and a function $\phi\in C^\infty(M)$ such that
$\phi$ is constant on each component of $M\setminus K$ and takes
distinct values on two unbounded components.
By the Riesz representation theorem, there exists $f$ such that
\[
 f-\phi\in\mathcal D,\qquad
 \int_M\bangle{\nabla f,\nabla\zeta}=0
 \quad\text{for all }\zeta\in\mathcal D.
\]
Since $f-\phi\in L^6(M)$ and both components have infinite volume,
$f$ is nonconstant. By elliptic regularity and \eqref{eq:comparison}
applied to $f-\phi$, we obtain
\[
 \Delta f=0\quad\text{in }M,\qquad
 \partial_\mu f=0\quad\text{on }\partial M,\qquad
 |\nabla f|\leq C G_N\quad\text{on }M.
\]

To cancel the boundary term in \eqref{eq:flux}, we use weights depending on
\[
 \omega=\frac{|\nu-\cos\theta\,E_4|^2}{\sin^2\theta}
 =1+\frac{2\cos\theta}{\sin^2\theta}
 \bigl(\cos\theta-\bangle{\nu,E_4}\bigr).
\]
By Lemma~\ref{lem:normal}, $\omega\leq1$ if $\cot^2\theta\geq9/2$.
We set $Q(\omega)=\omega\cot^2\theta-\tfrac14(\omega-1)^2$.
By \eqref{eq:basic}, we obtain
\begin{gather}
 \nabla\omega=-\frac{2\cos\theta}{\sin^2\theta}hY,\qquad
 \Delta\omega=2Q'|h|^2,\label{eq:radial}\\
 Q=\frac{\cos^2\theta}{\sin^4\theta}|Y|^2,\qquad
 Q'=\frac{\cos\theta}{\sin^2\theta}\bangle{\nu,E_4},\qquad
 Q-\omega Q'=\frac{\omega^2-1}{4}.\label{eq:cancel}
\end{gather}
Since $\bangle{\nu,E_4}=\cos\theta$ and $Y=-\sin\theta\,\mu$
on $\partial M$, we have
\[
 \omega=1,\qquad \partial_\mu\omega=2\cot\theta\,h_{\mu\mu}=2q.
\]

We consider the symmetric $2$-tensor
\[
 P=-|\nabla f|^2h-h(\nabla f,\nabla f)g
   +df\otimes h(\nabla f,\cdot)+h(\nabla f,\cdot)\otimes df .
\]
At a regular point of $f$, we choose an orthonormal frame
with $e_1=\nabla f/|\nabla f|$ and $e_2,e_3$ tangent to the level
surface $\Sigma$ of $f$.
Identifying symmetric $2$-tensors with their associated endomorphisms,
we have by \cite[\S 3]{LLX}
\begin{gather*}
 P\nabla f=0,\qquad P|_{\Sigma}=-|\nabla f|^2(h|_{\Sigma}+h_{11}g_{\Sigma}),\\
 \bangle{P,h}=|\nabla f|^2(2|he_1|^2-|h|^2),\\
 \Div P=\bangle{h,\nabla^2 f}\nabla f
 -h(\nabla^2 f\,\nabla f)-\nabla^2 f\,(h\nabla f).
\end{gather*}

Since $\partial_\mu f=0$, $e_1$ is tangent to $\partial M$ and
$\mu$ is tangent to $\Sigma$. Differentiating the Neumann condition
along $e_1$ gives
\begin{align*}
 0&=e_1\bangle{\nabla f,\mu}
 =\nabla^2f(e_1,\mu)+|\nabla f|h^{\partial M}(e_1,e_1),\\
 \partial_\mu|\nabla f|
 &=\nabla^2f(\mu,e_1)=-\cot\theta\,h_{11}|\nabla f|.
\end{align*}
By the boundary identity $P(\mu,\mu)=-|\nabla f|^2(h_{11}+h_{\mu\mu})$
of \cite[\S 3]{LLX} and $Y=-\sin\theta\,\mu$, we obtain
\[
 \frac{\cos\theta}{\sin^2\theta}\frac{\bangle{PY,\mu}}{|\nabla f|}
 =\cot\theta\,(h_{11}+h_{\mu\mu})|\nabla f|
 =q|\nabla f|-\partial_\mu|\nabla f| .
\]

We set
\begin{align*}
 u&=F(\omega)|\nabla f|,\\
 D&=\alpha(\omega)\nabla|\nabla f|
 +\frac{\cos\theta}{\sin^2\theta}\,\beta(\omega)\frac{PY}{|\nabla f|}
 +\frac{\gamma(\omega)}2|\nabla f|\nabla\omega .
\end{align*}
Here $F,\alpha,\beta,\gamma$ are continuous, piecewise smooth functions
of $\omega$, with $F>0$.
On $\partial M\cap\{|\nabla f|>0\}$, we have $\omega=1$ and
$\partial_\mu\omega=2q$. Hence
\[
 \bangle{D,\mu}-qu
 =\bigl(\alpha(1)-\beta(1)\bigr)\partial_\mu|\nabla f|
 +\bigl(\beta(1)+\gamma(1)-F(1)\bigr)q|\nabla f|.
\]
To make the boundary term in \eqref{eq:flux} vanish, we take
\begin{equation}\label{eq:matching}
 \alpha(1)=\beta(1),\qquad \beta(1)+\gamma(1)=F(1).
\end{equation}

We write $Y=Y_1e_1+Y_\Sigma$, where $Y_\Sigma\in T\Sigma$,
and denote contraction over $T\Sigma$ by $\bangle{\cdot,\cdot}_\Sigma$.
By \eqref{eq:basic} and the formula for $\Div P$, we obtain
\begin{equation}\label{eq:bulk}
 \begin{aligned}
 \Div\left(\frac{PY}{|\nabla f|}\right)
 &=\frac{\bangle{\Div P,Y}-\bangle{\nu,E_4}\bangle{P,h}}{|\nabla f|}
   -\frac{\nabla^2 f(PY,e_1)}{|\nabla f|^2}\\
 &=-\bangle{\nu,E_4}\frac{\bangle{P,h}}{|\nabla f|}
   +\bangle{\nabla^2 f+f_{11}g,Y_1h-he_1\otimes Y}_\Sigma .
 \end{aligned}
\end{equation}
Our remaining requirement is that the interior terms control both
$|\nabla^2 f|^2/|\nabla f|$ and $|h|^2|\nabla f|$.
In the \hyperref[pf:neumann]{Appendix} we combine \eqref{eq:bulk}
with Bochner's formula, complete the squares, and then choose the
coefficients subject to \eqref{eq:matching} to ensure that
\begin{equation}\label{eq:pointN}
    \mathcal E(u,D)\geq C^{-1}
    \left(\frac{|\nabla^2 f|^2}{|\nabla f|}
    +|h|^2|\nabla f|\right)
\end{equation}
on $\{|\nabla f|>0\}$, where $C$ depends only on $\theta$.
Moreover, by the definitions of $u$ and $D$, we have
\begin{equation*}
    |\nabla u|+|D|
    \leq C\bigl(|\nabla^2 f|+|h|\,|\nabla f|\bigr).
\end{equation*}
Taking $\eta=\eta_j$ in \eqref{eq:flux} and applying
Young's inequality together with \eqref{eq:pointN},
we obtain
\begin{align*}
    \int_{\{|\nabla f|>0\}}
    \eta_j^2\frac{|\nabla^2 f|^2}{|\nabla f|}
    &\leq C\int_M|\nabla f|\,|\nabla\eta_j|^2\\
    &\leq C\int_M G_N|\nabla\eta_j|^2
    \longrightarrow0
\end{align*}
as $j\to\infty$, where we have used
$|\nabla f|\leq CG_N$ and \eqref{eq:cut}.
It follows that $\nabla^2 f=0$ on $\{|\nabla f|>0\}$
and hence
\begin{equation*}
    \nabla|\nabla f|^2
    =2\nabla^2 f(\nabla f,\cdot)=0
    \quad\text{on }M.
\end{equation*}
Thus $|\nabla f|$ is constant and must vanish identically
since $|\nabla f|\to0$ at infinity. This contradicts the choice of $f$.
\end{proof}

\section{Proof of Theorem~\ref{thm:main}}

\begin{proposition}\label{prop:curvature}
For any $\eta\in\operatorname{Lip}_c(M)$,
\begin{equation}\label{eq:curvature}
 \int_M |h|^3 |\eta|^3 \leq C_\theta \int_M |\nabla\eta|^3.
\end{equation}
\end{proposition}

\begin{proof}
We first derive the boundary identity in \cite[(47)]{LLX}.
At a boundary point choose an orthonormal principal frame
$e_1,e_2,\mu$, with principal curvatures $\lambda_1,\lambda_2,\lambda_\mu$.
This is possible since $\mu$ is a principal direction.
Extend $e_1,e_2$ tangentially along $\partial M$. For $a=1,2$,
$h(e_a,\mu)$ vanishes identically there. At the point,
\[
 \nabla_{e_a}\mu=\cot\theta\,\lambda_a e_a,\qquad
 \bangle{\nabla_{e_a}e_a,\mu}=-\cot\theta\,\lambda_a .
\]
Thus Codazzi's equation gives, 
\begin{align*}
 (\nabla_\mu h)_{aa}
 &=(\nabla_{e_a}h)(e_a,\mu)\\
 &=-h(\nabla_{e_a}e_a,\mu)-h(e_a,\nabla_{e_a}\mu)
 =\cot\theta\,\lambda_a(\lambda_\mu-\lambda_a).
\end{align*}
Minimality gives both $\lambda_1+\lambda_2=-\lambda_\mu$ and
$(\nabla_\mu h)_{\mu\mu}=-\sum_{a=1}^2(\nabla_\mu h)_{aa}$. Hence
\begin{align*}
 \tfrac12\partial_\mu|h|^2
 &=\sum_{a=1}^2(\lambda_a-\lambda_\mu)(\nabla_\mu h)_{aa}\\
 &=-\cot\theta\sum_{a=1}^2\lambda_a(\lambda_a-\lambda_\mu)^2\\
 &=\cot\theta\bigl(2\lambda_\mu|h|^2-\tr(h^3)\bigr)
 =2q|h|^2-\cot\theta\,\tr(h^3).
\end{align*}
On $\partial M\cap\{|h|>0\}$ we divide by $|h|$ and use
$\partial_\mu\omega=2q$ and $\bangle{Y,\mu}=-\sin\theta$ to get
\begin{equation}\label{eq:curvboundary}
 \bangle{\nabla|h|-|h|\nabla\omega
 -\frac{\cos\theta}{\sin^2\theta}\frac{\tr(h^3)}{|h|}Y,\mu}=0 .
\end{equation}

Since $1$ need not be a regular value of $\omega$, we choose a regular
value $s>1$ sufficiently close to $1$. We set
\begin{align*}
 F(\omega)&=1+(\omega-s)_+,\qquad u=F(\omega)|h|,\\
 D&=\alpha(\omega)\nabla|h|
 -\beta(\omega)\frac{\cos\theta}{\sin^2\theta}\frac{\tr(h^3)}{|h|}Y
 +\frac{\gamma(\omega)}2|h|\nabla\omega
 \quad\text{on }\{|h|>0\}.
\end{align*}
We take $\alpha>0$ continuous, with $\alpha$ smooth and $\beta,\gamma$
constant on each side of $s$.

On $\partial M\cap\{|h|>0\}$, we have $\omega=1$, $u=|h|$ and
$\partial_\mu\omega=2q$. By \eqref{eq:curvboundary}, we obtain
\[
 \bangle{D,\mu}-qu
 =\bigl(\alpha(1)-\beta(1)\bigr)\partial_\mu|h|
 +\bigl(2\beta(1)+\gamma(1)-1\bigr)q|h|.
\]
Hence $\bangle{D,\mu}=qu$ if
\[
 \beta(1)=\alpha(1),\qquad 2\beta(1)+\gamma(1)=1 .
\]

At a fixed point where $\omega\ne s$ and $|h|>0$, we may assume
by homogeneity that $|h|=1$.
Since $\Div Y=0$ and $\Delta\omega=2Q'|h|^2$, we obtain from
\eqref{eq:radial}
\begin{align*}
 \Div D-\frac{|\nabla u|^2}{4u}
 &=\alpha\Delta|h|+\gamma Q'
   -\frac F4\bigl|\nabla|h|\bigr|^2
   -\frac{(F')^2}{4F}|\nabla\omega|^2\\
 &\quad-\frac{\cos\theta}{\sin^2\theta}
 \left[\beta\,\partial_Y\frac{\tr(h^3)}{|h|}
 -(F'-2\alpha'-\gamma)\bangle{hY,\nabla|h|}\right].
\end{align*}
We choose $\alpha$ so that
\[
 F'-2\alpha'-\gamma=\beta .
\]
By \eqref{eq:simons}, we obtain
\begin{align*}
 \mathcal E(u,D)
 &=F-\alpha+\gamma Q'-\frac{(F')^2}{4F}|\nabla\omega|^2
   +(\tfrac23\alpha-\tfrac14F)\bigl|\nabla|h|\bigr|^2\\
 &\quad+\alpha\left(|\nabla h|^2-\tfrac53\bigl|\nabla|h|\bigr|^2\right)\\
 &\quad-\beta\frac{\cos\theta}{\sin^2\theta}
 \left(\partial_Y\frac{\tr(h^3)}{|h|}-\bangle{hY,\nabla|h|}\right).
\end{align*}
For any tangent vector $\xi$, we have
\begin{align}
 2\left(\partial_\xi\frac{\tr(h^3)}{|h|}-\bangle{h\xi,\nabla|h|}\right)
 &\leq|\nabla h|^2-\tfrac53\bigl|\nabla|h|\bigr|^2\notag\\
 &\quad+\min\left\{\tfrac94|\xi|^2,\tfrac92|\xi|^2-6|h\xi|^2\right\}.
 \label{eq:cubic}
\end{align}

At the fixed point, we choose a geodesic orthonormal frame
such that $h_{ij}=\lambda_i\delta_{ij}$. Since $\tr h=0$, for distinct $i,j,k$ we have
\[
 \lambda_j+\lambda_k=-\lambda_i,\qquad
 \partial_i(h_{jj}+h_{kk})=-\partial_i h_{ii}.
\]
Using $|h|=1$ at the point, we obtain
\[
 2\partial_i|h|
 =2\sum_\ell\lambda_\ell\partial_i h_{\ell\ell}
 =3\lambda_i\partial_i h_{ii}
  +(\lambda_j-\lambda_k)\partial_i(h_{jj}-h_{kk}).
\]
Since $\lambda_i(\lambda_i^2-\tfrac12|h|^2)=\lambda_1\lambda_2\lambda_3$
for each $i$, we have
\begin{equation}\label{eq:tracecube}
 \tr(h^3)g=3h\left(h^2-\tfrac12|h|^2g\right).
\end{equation}
We divide \eqref{eq:tracecube} by $|h|$ and take the covariant
derivative along $e_i$. We obtain
\begin{align*}
 \partial_i\left(\frac{\tr(h^3)}{|h|}\right)-\lambda_i\partial_i|h|
 &=3(\lambda_i^2-\tfrac12)\partial_i\left(\frac{h_{ii}}{|h|}\right)
   +2\lambda_i(3\lambda_i\partial_i h_{ii}-2\partial_i|h|)\\
 &=3(\lambda_i^2-\tfrac12)\partial_i\left(\frac{h_{ii}}{|h|}\right)
   -2\lambda_i(\lambda_j-\lambda_k)\partial_i(h_{jj}-h_{kk}).
\end{align*}
Since $\tr h=0$ and $|h|=1$ at the point, we have
\begin{align*}
 &(\partial_i h_{ii})^2+3(\partial_i h_{jj})^2+3(\partial_i h_{kk})^2
   -\tfrac53(\partial_i|h|)^2\\
 &=\tfrac53\sum_\ell\left|\partial_i\left(\frac{h_{\ell\ell}}{|h|}\right)\right|^2
   +\tfrac23|\partial_i(h_{jj}-h_{kk})|^2\\
 &\geq\tfrac32\left|\partial_i\left(\frac{h_{ii}}{|h|}\right)\right|^2
   +\tfrac23|\partial_i(h_{jj}-h_{kk})|^2 .
\end{align*}
Hence Young's inequality gives
\begin{align*}
 2\xi_i\left(\partial_i\left(\frac{\tr(h^3)}{|h|}\right)
              -\lambda_i\partial_i|h|\right)
 &\leq(\partial_i h_{ii})^2+3(\partial_i h_{jj})^2+3(\partial_i h_{kk})^2
       -\tfrac53(\partial_i|h|)^2\\
 &\quad+6\big[(\lambda_i^2-\tfrac12)^2
       +\lambda_i^2(\lambda_j-\lambda_k)^2\big]\xi_i^2 .
\end{align*}
By the Codazzi equation, we have
\[
 \sum_i(\partial_i h_{ii})^2+3\sum_{i\ne j}(\partial_i h_{jj})^2
 =|\nabla h|^2-6(\partial_1 h_{23})^2\leq|\nabla h|^2 .
\]
Since $(\lambda_j-\lambda_k)^2=2-3\lambda_i^2$, summing over $i$ gives
\begin{align*}
 &2\left(\partial_\xi\frac{\tr(h^3)}{|h|}
        -\bangle{h\xi,\nabla|h|}\right)
   -|\nabla h|^2+\tfrac53\bigl|\nabla|h|\bigr|^2\\
 &\leq\tfrac32|\xi|^2+6|h\xi|^2-12|h^2\xi|^2\\
 &=\tfrac94|\xi|^2-12|h^2\xi-\tfrac14\xi|^2\\
 &=\tfrac92|\xi|^2-6|h\xi|^2-12|h^2\xi-\tfrac12\xi|^2 .
\end{align*}
This proves \eqref{eq:cubic}.

In \eqref{eq:cubic} take $\xi=\beta\cos\theta\,Y/(2\alpha\sin^2\theta)$.
By \eqref{eq:radial} and \eqref{eq:cancel}, $4\alpha^2|\xi|^2=\beta^2Q$
and $4\alpha h\xi=-\beta\nabla\omega$. Thus
\begin{align*}
 \mathcal E(u,D)-(\tfrac23\alpha-\tfrac14F)\bigl|\nabla|h|\bigr|^2
 &\geq F-\alpha+\gamma Q'
 -\frac{(F')^2}{4F}|\nabla\omega|^2\\
 &\qquad\quad-\frac{\beta^2}{4\alpha}
 \min\left\{\tfrac94Q,\ \tfrac92Q-\tfrac32|\nabla\omega|^2\right\}.
\end{align*}

For $\omega<s$, the boundary
conditions and $2\alpha'+\beta+\gamma=0$ give
\[
 \beta=\alpha(1),\qquad \gamma=1-2\alpha(1),\qquad
 2\alpha'=\alpha(1)-1 .
\]
We choose $\tfrac38<\alpha(1)<\tfrac{16}{41}$.
For $\omega\leq1$, we have $\alpha\geq\alpha(1)$ and
$Q'\geq Q\geq0$ by \eqref{eq:cancel}. Hence
\begin{align*}
 \tfrac23\alpha-\tfrac14F
 &\geq\tfrac23\left(\alpha(1)-\tfrac38\right)>0,\\
 \gamma Q'-\frac{9\beta^2}{16\alpha}Q
 &\geq\left(1-2\alpha(1)-\tfrac9{16}\alpha(1)\right)Q
 =\left(1-\tfrac{41}{16}\alpha(1)\right)Q\geq0.
\end{align*}

For $\omega>s$, we take $\alpha'=3/8$. Since $F'=1$, we have
\[
 \beta+\gamma=\tfrac14,\qquad
 \alpha-\tfrac38F=\alpha(s)-\tfrac38>0
\]
for $s$ sufficiently close to $1$.
By \eqref{eq:radial} and $|hY|^2\leq\tfrac23|Y|^2$, we obtain
\[
 |\nabla\omega|^2=\frac{4\cos^2\theta}{\sin^4\theta}|hY|^2
 \leq\tfrac83 Q .
\]
Since $3Q-|\nabla\omega|^2\geq0$ and $\tfrac{3}{8\alpha}\leq\tfrac1F$,
we have
\[
 \frac{|\nabla\omega|^2}{4F}
 +\frac{3\beta^2}{8\alpha}\bigl(3Q-|\nabla\omega|^2\bigr)
 \leq\frac{3\beta^2}{F}Q
 +\frac{1/4-\beta^2}{F}|\nabla\omega|^2 .
\]
To cancel the last term and combine the
first with $\gamma Q'$ as $\gamma(Q'-Q/F)$ in the lower bound,
we require $\beta^2=1/4$ and $\gamma=3\beta^2$. Hence on $\omega>s$
\[
 \beta=-\tfrac12,\qquad \gamma=\tfrac34,\qquad 2\alpha'=\tfrac34 .
\]

By \eqref{eq:tracecube} and \eqref{eq:radial}, we obtain
\begin{align*}
 \frac{\cos\theta}{\sin^2\theta}\tr(h^3)Y
 &=\tfrac34|h|^2\nabla\omega-\tfrac32h^2\nabla\omega,\\
 \frac{\cos\theta}{\sin^2\theta}\tr(h^3)\bangle{Y,\nabla\omega}
 &=\tfrac34|h|^2|\nabla\omega|^2-\tfrac32|h\nabla\omega|^2\\
 &\geq-\tfrac14|h|^2|\nabla\omega|^2 .
\end{align*}
The last step uses $|h\nabla\omega|^2\leq\tfrac23|h|^2|\nabla\omega|^2$
from Section~\ref{sec:pre}. Denote by $D^\pm$ the traces from
$\{\omega>s\}$ and $\{\omega<s\}$, respectively. Since $\alpha$
is continuous,
\begin{align*}
 D^+-D^-&=\bigl(\alpha(1)-\tfrac18\bigr)|h|\nabla\omega
 +\bigl(\alpha(1)+\tfrac12\bigr)\frac{\cos\theta}{\sin^2\theta}
 \frac{\tr(h^3)}{|h|}Y,\\
 \bangle{D^+-D^-,\nabla\omega}
 &\geq\tfrac14(3\alpha(1)-1)|h|\,|\nabla\omega|^2\geq0 .
\end{align*}
Let $\eta\in\operatorname{Lip}_c(\{|h|>0\})$.
By the divergence theorem on $\{\omega<s\}$ and $\{\omega>s\}$, we obtain
\[
 \int_{M\setminus\{\omega=s\}}\Div(\eta^2D)-\int_{\partial M}qu\eta^2
 =-\int_{\{\omega=s\}}\eta^2
 \frac{\bangle{D^+-D^-,\nabla\omega}}{|\nabla\omega|}\leq0 .
\]
We let $s\downarrow1$ through regular values of $\omega$.
By dominated convergence, we obtain \eqref{eq:flux} with
$F(\omega)=\max\{1,\omega\}$. At $\omega=1$ we take the left limits
of $F'$, $\alpha'$, $\beta$ and $\gamma$.
For $|h|=1$, the preceding estimates and \eqref{eq:cancel} give
\begin{align*}
 &\mathcal E(u,D)-(\tfrac23\alpha-\tfrac14F)\bigl|\nabla|h|\bigr|^2\\
 &\quad\geq
 \begin{cases}
 1-\alpha=\dfrac{1+\omega}{2}(1-\alpha(1)), & \omega\leq1,\\[6pt]
 \omega-\alpha+\dfrac34(Q'-Q/\omega)
 =1-\alpha(1)+\dfrac{\omega-1}{16}\left(7-\dfrac3\omega\right),
 & \omega>1
 \end{cases}\\
 &\quad\geq\tfrac12(1-\alpha(1))>0 .
\end{align*}
Since $\alpha-\tfrac38 F\geq\alpha(1)-\tfrac38>0$, homogeneity gives
\[
 \mathcal E(u,D)\geq C^{-1}
 \left(|h|^3+\frac{\bigl|\nabla|h|\bigr|^2}{|h|}\right).
\]
Thus
\[
 |\nabla u-2D|^2
 \leq C_\theta\left(|h|^4+\bigl|\nabla|h|\bigr|^2\right)
 \leq C_\theta |h|\,\mathcal E(u,D).
\]
We test \eqref{eq:flux} with $|\eta|^{3/2}\min\{1,(|h|/\eps-1)_+\}$ and let
$\eps\downarrow0$ as in Section~\ref{sec:pre}. By Young's inequality, we obtain
\begin{align*}
 \int_M |h|^3|\eta|^3
 &\leq C\int_M |\eta|^3\mathcal E(u,D)
 \leq C_\theta\int_M |h|\,|\eta|\,|\nabla\eta|^2\\
 &\leq \tfrac12\int_M |h|^3|\eta|^3+C_\theta\int_M|\nabla\eta|^3 ,
\end{align*}
which proves \eqref{eq:curvature}.
\end{proof}

\begin{proposition}\label{prop:energy}
Let $\eta_j$ be as in Lemma~\ref{lem:potential}. For all sufficiently large $j$, we have
\[
 \int_M|\nabla\eta_j|^3\leq \frac{C}{j^2}.
\]
\end{proposition}

\begin{proof}
We choose a ball $B$ with $\supp\rho\subset B\Subset\mathring M$ and set
$\tau_0=\min_{\overline B}G_N$.
For a regular value $\tau\in(0,\tau_0)$,
set $\Sigma_\tau=\{G_N=\tau\}$. Since $G_N\to0$ at infinity,
$\{G_N\geq \tau\}$ is compact. The Neumann condition gives
$\mu\in T\Sigma_\tau$ on $\partial\Sigma_\tau$.

For any bounded component $\Omega$ of $M\setminus\Sigma_\tau$,
integration by parts gives
\[
 0<\int_\Omega|\nabla G_N|^2
 =-\int_\Omega(G_N-\tau)\Delta G_N
 =\int_\Omega(G_N-\tau)\rho .
\]
Thus every bounded component meets the ball $B\subset\{G_N>\tau\}$.
Hence $\{G_N>\tau\}$ is the unique bounded component.
By Proposition~\ref{prop:end},
$\{G_N<\tau\}$ is also connected. Suppose $\Sigma_\tau$ is disconnected.
We can choose a loop in $\mathring M$ that crosses two distinct
components of $\Sigma_\tau$ transversely, each exactly once.
Its intersection number with either component is one modulo two,
contradicting simple connectivity. Thus $\chi(\Sigma_\tau)\leq2$.

Choose the unit normal $N=\nabla G_N/|\nabla G_N|$ on $\Sigma_\tau$.
The second fundamental form and mean curvature of $\Sigma_\tau$ are
\[
 \mathrm{II}=\frac{\nabla^2G_N|_{T\Sigma_\tau}}{|\nabla G_N|},\qquad
 H_\Sigma=\tr\mathrm{II}.
\]
Denote by $K_\Sigma$ the Gauss curvature of $\Sigma_\tau$.
In \eqref{eq:flux} take
\[
 u=|\nabla\log G_N|,\qquad D=\nabla u-\tfrac12u\nabla\log G_N .
\]
Let $\kappa$ denote the geodesic curvature of $\partial\Sigma_\tau$ in $\Sigma_\tau$.
By the Neumann condition and \eqref{eq:bdry},
\begin{align*}
 \bangle{D,\mu}-qu
 &=\partial_\mu u-qu=-\big(h^{\partial M}(N,N)+q\big)u\\
 &=\big(H^{\partial M}-h^{\partial M}(N,N)\big)u=\kappa u .
\end{align*}
Since $\Delta\log G_N=-u^2$, we have
\begin{align*}
 \partial_N\log u&=-H_\Sigma-u,\qquad
 \bangle{\nabla u-2D,N}=u(H_\Sigma+2u),\\
 \frac{\Delta u}{u}
 &=|\mathrm{II}|^2+|\nabla_\Sigma\log u|^2-|hN|^2-2\partial_Nu.
\end{align*}
The Gauss equation
$2K_\Sigma=2|hN|^2-|h|^2+H_\Sigma^2-|\mathrm{II}|^2$ gives
\begin{align*}
 \frac{\mathcal E(u,D)}u+K_\Sigma
 &=\tfrac12|h|^2+\tfrac12\big(|\mathrm{II}|^2-\tfrac12 H_\Sigma^2\big)
     +\tfrac34|\nabla_\Sigma\log u|^2\\
 &\quad+\tfrac12(H_\Sigma+2u)^2+\tfrac34u^2 .
\end{align*}
Since $G_N$ is harmonic on $\{G_N<\tau_0\}$, the same argument as in
Section~\ref{sec:pre} applies with $\sigma=\nabla G_N$. By the Gauss equation,
\[
 u|K_\Sigma|\leq C u\big(|h|^2+|\mathrm{II}|^2\big)
 \leq C\left(u|h|^2+\frac{|\nabla^2G_N|^2}{G_N|\nabla G_N|}\right)
 \in L^1_{\mathrm{loc}}(\{G_N<\tau_0\}).
\]
In \eqref{eq:flux} take $\eta=\psi(G_N)$ with
$\psi\in\operatorname{Lip}_c((0,\tau_0))$. Since $\nabla\eta=uG_N\psi'(G_N)N$,
Young's inequality gives
\[
 \eta\bangle{\nabla u-2D,\nabla\eta}
 \leq\tfrac12u(H_\Sigma+2u)^2\eta^2+\tfrac12u|\nabla\eta|^2 .
\]
By the coarea formula and the Gauss--Bonnet theorem,
we obtain
\begin{align}
 \tfrac34\int_M u^3\big(\eta^2-2G_N^2\psi'(G_N)^2\big)
 &\leq\int_M uK_\Sigma\eta^2+\int_{\partial M}u\kappa\eta^2\notag\\
 &=2\pi\int_0^{\tau_0}\chi(\Sigma_\tau)\psi(\tau)^2\,\frac{d\tau}\tau\notag\\
 &\leq4\pi\int_0^{\tau_0}\psi(\tau)^2\,\frac{d\tau}\tau .\label{eq:logtest}
\end{align}

For $e^{-j}<\tau_0/2$, set
\[
 \psi(\tau)=\min\big\{(e^{2j}\tau)^{1/\sqrt2},\,1,\,(3-4\tau/\tau_0)_+\big\}.
\]
Then
\[
 \psi(\tau)^2-2\tau^2\psi'(\tau)^2=
 \begin{cases}
  0,&0<\tau<e^{-2j},\\
  1,&e^{-2j}<\tau<\tau_0/2 .
 \end{cases}
\]
For fixed $j$, we have $\psi(\tau)+\tau|\psi'(\tau)|\leq C_j \tau^{1/\sqrt2}$.
By the coarea formula, we obtain
\[
 \int_{\{G_N<\tau_0\}}G_N^{\sqrt2}u^3
 \leq \sup_M u\int_0^{\tau_0}\tau^{\sqrt2-2}\,d\tau<\infty .
\]
For $\eps>0$, apply \eqref{eq:logtest} to $(\psi-\eps)_+\in\operatorname{Lip}_c((0,\tau_0))$
and let $\eps\rightarrow0$. By dominated convergence theorem, we obtain
\[
 \tfrac34\int_M u^3\bigl(\psi(G_N)^2-2G_N^2\psi'(G_N)^2\bigr)
 \leq 4\pi\int_0^{\tau_0}\psi(\tau)^2\,\frac{d\tau}{\tau}\leq Cj .
\]
Since $\{\tau_0/2\leq G_N\leq 3\tau_0/4\}$ is compact, we have
\[
 \int_{\{e^{-2j}<G_N<\tau_0/2\}}u^3\leq Cj .
\]
By \eqref{eq:cutder} and $e^{-j}<\tau_0/2$, we conclude that
\[
 \int_M|\nabla\eta_j|^3
 \leq \frac{C}{j^3}\int_{\{e^{-2j}<G_N<e^{-j}\}}u^3
 \leq \frac{C}{j^2}.\qedhere
\]
\end{proof}

\begin{proof}[Proof of Theorem~\ref{thm:main}]
If $M$ is nonflat, apply Lemma~\ref{lem:model}.
By Propositions~\ref{prop:curvature} and~\ref{prop:energy},
\[
 \int_M |h|^3\eta_j^3\leq C_\theta\int_M|\nabla\eta_j|^3\leq C_\theta j^{-2}.
\]
Letting $j\to\infty$ gives $h\equiv0$, contrary to $|h|(o)=1$.
\end{proof}

\appendix
\section*{Appendix. Two auxiliary estimates}

\begin{proof}[Proof of Lemma~\ref{lem:local}]
\phantomsection\label{pf:dirichlet}
Recall that $\Div h=\nabla H=0$ by minimality and Codazzi equation. Thus
\[
 (\Div h^2)_j=(\nabla_i h_{ik})h_{kj}+h_{ik}\nabla_i h_{kj}
 =h_{ik}\nabla_j h_{ki}=\tfrac12\nabla_j|h|^2 .
\]
Commuting the covariant derivatives of $G$ and using \eqref{eq:basic},
we obtain
\begin{equation}\label{eq:dirdiv}
 \Div(\nabla^2G-\Delta G\,g+Gh^2)
 =(\Ric_M+h^2)\nabla G+G\Div(h^2)
 =\tfrac G2\nabla|h|^2 .
\end{equation}
We use \eqref{eq:flux} with the auxiliary function
$v=(|\nabla G|^2+\tfrac32 G^2|h|^2)^{1/2}$ of Section~\ref{sec:ends}.
On $\{v>0\}$, let
\begin{align*}
 b&=\frac1{16}\left(9+5\frac{|\nabla G|^2}{v^2}\right),\\
 D&=\frac1v\left[(\nabla^2G-\Delta G\,g+Gh^2-bG|h|^2g)\nabla G
 +\tfrac38G^2\nabla|h|^2\right].
\end{align*}
By Hopf's lemma, $v=-\partial_\mu G>0$ on
$\Omega\cap\partial M$. Since $G=\Delta G=0$, we have
\[
 vD=\nabla^2G\,\nabla G=\tfrac12\nabla|\nabla G|^2=v\nabla v .
\]
By the boundary identity in Section~\ref{sec:ends}, $\bangle{D,\mu}=\partial_\mu v=qv$.

We claim that
\[
 v\mathcal E(v,D)\geq C^{-1}\bigl(v^2|h|^2+|\nabla v-2D|^2\bigr)
 \quad\text{on }\{v>0\}.
\]
At a fixed point where $|h|>0$, we may assume that $|h|^2=6$ and $v=1$.
Then for some unit vector $e$, we have
\[
 \nabla G=|\nabla G|e,\qquad |\nabla G|^2+9G^2=1,\qquad
 \Delta G=-6\gamma G .
\]
By $\tr(h^4)=|h|^4/2$ and Cauchy's inequality on $e^\perp$, we obtain
\begin{align*}
 |\nabla^2G|^2+G\bangle{h^2,\nabla^2G}
 &=|\nabla^2G+\tfrac G2 h^2|^2-\tfrac92G^2\\
 &\geq\tfrac32\bigl|\nabla_e\nabla G+\tfrac G2 h^2e-G(1-2\gamma)e\bigr|^2\\
 &\quad+3G^2(1-2\gamma)^2-\tfrac92G^2 .
\end{align*}
By the definitions of $v$, $b$ and $D$, we have
\begin{align*}
 \nabla v&=|\nabla G|\nabla_e\nabla G+9G\nabla G+\tfrac34G^2\nabla|h|^2,\\
 \nabla b&=\tfrac58\bigl(|\nabla G|\nabla_e\nabla G-|\nabla G|^2\nabla v\bigr),\\
 2D-\nabla v&=|\nabla G|\nabla_e\nabla G
 +G\bigl[2h^2+(12\gamma-12b-9)g\bigr]\nabla G .
\end{align*}
By \eqref{eq:simons},
\[
 \tfrac38G^2\Delta|h|^2
 \geq\tfrac54G^2\bigl|\nabla|h|\bigr|^2-27G^2
 =\tfrac56\bigl|\tfrac G4\nabla|h|^2\bigr|^2-27G^2 .
\]
Combining this with \eqref{eq:dirdiv}, we obtain
\begin{align*}
 \Div(vD)&\geq|\nabla^2G+\tfrac G2 h^2|^2
 -9G^2\bigl(\tfrac72+4\gamma(\gamma-b)\bigr)-6b|\nabla G|^2\\
 &\quad+\tfrac56\bigl|\tfrac G4\nabla|h|^2\bigr|^2
 +G\bangle{(\tfrac54-b)\nabla|h|^2-6\nabla b,\nabla G}.
\end{align*}
Since $v=1$ at the point, we have
\[
 \mathcal E=6+\Div(vD)-\tfrac34|\nabla v|^2
 -\tfrac12\bangle{2D-\nabla v,\nabla v}.
\]
Let $k=9G^2(4\gamma-\tfrac{15}4|\nabla G|^2)-\tfrac{17}6$.
Completing the squares, we obtain
\begin{align*}
 &12(2+|\nabla G|^2)\mathcal E\\
 &\geq(2+|\nabla G|^2)
 \left|12G\nabla_e\nabla G-\tfrac34G|\nabla G|\nabla|h|^2+6G^2h^2e+ke\right|^2\\
 &\quad+(2+|\nabla G|^2)
 \left|\tfrac G4\nabla|h|^2+(12b-10)\nabla G\right|^2\\
 &\quad+\left|(2+|\nabla G|^2)\nabla_e\nabla G
 +G(1+2|\nabla G|^2)h^2e
 +3G(\tfrac52-\tfrac{33}2|\nabla G|^2-k)e\right|^2\\
 &\quad+\tfrac{11}{12}-\tfrac{45}8 G^2|\nabla G|^2+\tfrac54|\nabla G|^6
 +\tfrac32 G^2\left[(48b-5)|h\nabla G|^2+3|h^2\nabla G|^2\right]\\
 &\quad+9G^2(\tfrac{29}{24}-\gamma)
 \left[24\gamma(4-|\nabla G|^2)+15|\nabla G|^4
 +12(12-|he|^2)|\nabla G|^2+22\right].
\end{align*}
Since $9G^2|\nabla G|^2\leq1/4$ and $|he|^2\leq4$, we obtain
\[
 1+|2D-\nabla v|^2\leq C(1+|\nabla_e\nabla G|^2)\leq C\mathcal E.
\]
The claim follows by homogeneity.
Where $h=0$ and $v>0$, we have $D=\nabla v$ and
$v\mathcal E\geq|\nabla v|^2/4$ since $\Delta G=0$ and
$|\nabla^2G|^2\geq\tfrac32|\nabla v|^2$.

Let $\sigma=(\nabla G,\sqrt{3/2}\,Gh)$, so that $v=|\sigma|$.
Since $|\Delta G|\leq C|h|v$, we have
\[
 \bigl|\nabla|\nabla G|\bigr|
 \leq\sqrt{\tfrac23}\,\bigl|\nabla^2G-\tfrac13\Delta G\,g\bigr|
 +\tfrac13|\Delta G|
 \leq\sqrt{\tfrac23}\,|\nabla^2G|+C|h|v .
\]
For any $2/3<a<1$, \eqref{eq:simons} and Young's inequality give
\begin{align*}
 |\nabla v|^2&\leq\bigl|\nabla|\nabla G|\bigr|^2+\tfrac32|\nabla(G|h|)|^2
 \leq a|\nabla\sigma|^2+C|h|^2v^2,\\
 |D|&\leq C(|\nabla\sigma|+|h|v).
\end{align*}
We use the cutoff function of Section~\ref{sec:pre} in \eqref{eq:flux}.
The claim and Young's inequality give
\[
 \int_\Omega G|h|^3\eta^2
 \leq\int_\Omega v|h|^2\eta^2
 \leq C\int_\Omega\eta^2\mathcal E(v,D)
 \leq C\int_\Omega v|\nabla\eta|^2 .\qedhere
\]
\end{proof}

\begin{proof}[Proof of \eqref{eq:pointN}]
\phantomsection\label{pf:neumann}At a fixed regular point $p$ of $f$, we choose an
orthonormal frame as in Proposition~\ref{prop:end}.
Repeated indices $i,j$ are summed over $2,3$.
Replacing $f$ by $f/|\nabla f|(p)$, we may assume that $\nabla f(p)=e_1$.
For a $2$-tensor $T$, set
\[
 T^\circ_{ij}:=\tfrac12(T_{ij}+T_{ji})
 -\tfrac12(T_{22}+T_{33})\delta_{ij}.
\]
Since $\Delta f=0$ and $\tr h=0$, we have
\[
 (\nabla^2 f)^\circ_{ij}
 =f_{ij}+\tfrac12 f_{11}\delta_{ij},\qquad
 h^\circ_{ij}=h_{ij}+\tfrac12 h_{11}\delta_{ij}.
\]
At $p$, $\bigl|\nabla|\nabla f|\bigr|^2=f_{11}^2+f_{1i}f_{1i}$.
By \eqref{eq:basic} and Bochner's formula, we obtain
\begin{align*}
 \Delta|\nabla f|
 &=|\nabla^2 f|^2-\bigl|\nabla|\nabla f|\bigr|^2-|he_1|^2\\
 &=|(\nabla^2 f)^\circ|^2+\tfrac12 f_{11}^2+f_{1i}f_{1i}-|he_1|^2 .
\end{align*}
Since $\Delta\omega=2Q'|h|^2$, we have at $p$
\begin{align*}
 \nabla u&=F\nabla|\nabla f|+F'\nabla\omega,\\
 \Div D&=\alpha\Delta|\nabla f|+\gamma Q'|h|^2
 +\left(\alpha'+\tfrac{\gamma}{2}\right)\bangle{\nabla\omega,\nabla|\nabla f|}
 +\tfrac{\gamma'}{2}|\nabla\omega|^2\\
 &\quad+\frac{\cos\theta}{\sin^2\theta}
 \left[\beta\Div\left(\frac{PY}{|\nabla f|}\right)
 +\beta'\bangle{\nabla\omega,PY}\right].
\end{align*}
Since $\tr_\Sigma(Y_1h-he_1\otimes Y)=-(hY)_1$ and
$\tr_\Sigma(\nabla^2 f+f_{11}g)=f_{11}$, the last term of
\eqref{eq:bulk} is
\[
 \bangle{(\nabla^2 f)^\circ,(Y_1h-he_1\otimes Y)^\circ}
 -\tfrac12 f_{11}(hY)_1 .
\]
Using \eqref{eq:radial}, \eqref{eq:bulk} and
$\bangle{P,h}=2|he_1|^2-|h|^2$, we obtain
\begin{align*}
 \mathcal E(u,D)
 &=(F+(\gamma+\beta)Q')|h|^2-(\alpha+2\beta Q')|he_1|^2\\
 &\quad-\frac{\cos^2\theta}{\sin^4\theta}
 \left[\left(\frac{(F')^2}{F}-2\gamma'\right)|hY|^2+2\beta'\bangle{hY,PY}\right]\\
 &\quad+\alpha|(\nabla^2 f)^\circ|^2
 +\frac{\beta\cos\theta}{\sin^2\theta}
 \bangle{(\nabla^2 f)^\circ,(Y_1h-he_1\otimes Y)^\circ}\\
 &\quad+\tfrac14(4\alpha-F)f_{1i}f_{1i}
   -\tfrac12(F'-2\alpha'-\gamma)f_{1i}\nabla_i \omega\\
 &\quad+\tfrac14(2\alpha-F)f_{11}^2
   -\tfrac12(F'-2\alpha'-\gamma-\beta/2)f_{11}\nabla_1 \omega .
\end{align*}
To make the three Hessian coefficients positive we require
$2\alpha>F>0$. Completing the squares in $f_{1i}$ and $f_{11}$
leads to the two coefficients
\begin{align*}
 a&=\frac{(F')^2}{F}-2\gamma'+\frac{(F'-2\alpha'-\gamma)^2}{4\alpha-F},\\
 b&=\frac{(F')^2}{F}-2\gamma'+\frac{(F'-2\alpha'-\gamma-\beta/2)^2}{2\alpha-F}.
\end{align*}
Completing the squares, we obtain
\begin{align*}
 \mathcal E(u,D)
 &\geq\tfrac12(F+Q'(\gamma+\beta))(2|h|^2-3|he_1|^2)
  +\big(\tfrac32F-\alpha+\tfrac12Q'(3\gamma-\beta)\big)|he_1|^2\\
 &\quad-\frac{\cos^2\theta}{\sin^4\theta}\Big[
 \frac{\beta^2}{4\alpha}|(Y_1h-he_1\otimes Y)^\circ|^2
 +b(hY)_1^2+a|(hY)_\Sigma|^2+2\beta'\bangle{hY,PY}\Big].
\end{align*}
Since $2|h^\circ Y_\Sigma|^2=|h^\circ|^2|Y_\Sigma|^2$
and $(hY)_\Sigma+PY=Y_1(he_1)_\Sigma-h_{11}Y_\Sigma$, we have
\begin{align*}
 |(hY)_\Sigma-PY|^2+2|(Y_1h-he_1\otimes Y)^\circ|^2
 &=|Y|^2(2|h|^2-3|he_1|^2),\\
 |(hY)_\Sigma+PY|^2+(hY)_1^2
 &=|Y|^2|he_1|^2-(h_{12}Y_3-h_{13}Y_2)^2 .
\end{align*}
We take $\gamma$ constant, so that $a,b\geq0$. Since $PY\in T\Sigma$,
we have
\begin{align*}
 &a|(hY)_\Sigma|^2+2\beta'\bangle{hY,PY}\\
 &\quad=\left(\tfrac{2a}{7}-\tfrac{\beta'}2\right)|(hY)_\Sigma-PY|^2
       +\left(2a+\tfrac{\beta'}2\right)|(hY)_\Sigma+PY|^2
       -\tfrac a7|3(hY)_\Sigma+4PY|^2 .
\end{align*}
Since $Q=\frac{\cos^2\theta}{\sin^4\theta}|Y|^2$, it suffices to show that
\begin{align*}
 2F+2\gamma Q'+2(Q\beta)'
 &>Q\max\left\{\frac{\beta^2}{2\alpha}+2\beta',\ \tfrac87a\right\},\\
 \tfrac32F-\alpha+\tfrac12Q'(3\gamma-\beta)
 &>Q\max\left\{b,\ 2a+\tfrac{\beta'}2\right\}.
\end{align*}
Since $3|he_1|^2\leq2|h|^2$, the two inequalities give
$\mathcal E(u,D)>0$ for $h\ne0$. For $h=0$, the estimate in
Section~\ref{sec:pre} gives
\[
 \mathcal E(u,D)
 =\alpha|\nabla^2 f|^2-\left(\alpha+\tfrac F4\right)
   \bigl|\nabla|\nabla f|\bigr|^2
 \geq\frac{2\alpha-F}{6}|\nabla^2 f|^2 .
\]
Since $2\alpha>F$, we obtain by compactness
\[
 \mathcal E(u,D)\geq C^{-1}
 \quad\text{on }\{|\nabla^2 f|^2+|h|^2=1\}.
\]
Here we take one-sided limits at $\omega=1$. On $\{\omega=1\}$
we use left derivatives since $\nabla\omega=0$ almost everywhere there.

For $\omega\leq1$, we take
\[
 F=12,\qquad \alpha=\beta+3(1-\omega),\qquad
 (\gamma,\beta)=
 \begin{cases}
 (3,9),&\cot^2\theta\leq9/2,\\
 (4,8),&\cot^2\theta>9/2 .
 \end{cases}
\]
Then \eqref{eq:matching} holds. Since $8\leq \beta\leq\alpha\leq12$, we have
\[
 2a=\frac{(6-\gamma)^2}{2\alpha-6}<1,\qquad
 b=\frac{\gamma^2}{8(\alpha-6)}\leq1,\qquad
 \frac{\beta^2}{2\alpha}\leq\frac \beta2\leq\frac92 .
\]
Since $0\leq Q(\omega)\leq Q(1)=\cot^2\theta\leq Q'(\omega)$ by \eqref{eq:cancel}, we obtain
\begin{align*}
 2F+2\gamma Q'+2(Q\beta)'&=2F(1+Q')=24(1+Q')>\tfrac92 Q,\\
 \tfrac32F-\alpha+\tfrac12(3\gamma-\beta)Q'-Q
 &\geq 6+(2\gamma-7)Q\geq 6-\tfrac92>0 .
\end{align*}

If $\omega>1$, then $\cot^2\theta<9/2$ by Lemma~\ref{lem:normal}. Hence
\[
 4Q<18\omega-(\omega-1)^2=20\omega-\omega^2-1,\qquad (Q/\omega)'=\tfrac14(\omega^{-2}-1).
\]
To use the identity for $(Q/\omega)'$, we choose $\beta$ affine in $1/\omega$.
Set
\[
 \gamma(\omega)=3,\qquad F(\omega)=2(\omega+5),\qquad
 2\alpha(\omega)-F(\omega)=\frac{F(\omega)}{2\omega},\qquad
 \beta(\omega)=\frac{14}\omega-5 .
\]
The weights agree at $\omega=1$, and $3\gamma-\beta=14(1-1/\omega)$. We have
\[
 a=\frac2{\omega+5}+\frac{(3-5/\omega^2)^2}{2\omega+12+10/\omega}
 \leq\frac{13}{2(\omega+5)},\qquad a<\tfrac58 .
\]
Indeed, for $1<\omega\leq2$, $a\leq1/3+1/5$. For $\omega\geq2$,
\[
 8(\omega+5)(1+1/\omega)(\tfrac58-a)
 =5\omega-22+\frac9\omega+\frac{20}{\omega^2}\left(6-\frac5{\omega^2}\right)
 \geq 5\omega+\frac{80}{\omega^2}-22>0 .
\]
Since $\beta^2+4\alpha \beta'<25-140/\omega<\omega+5<\alpha$, we obtain
\begin{align*}
 \frac{\beta^2}{2\alpha}+2\beta'&<\tfrac12,\\
 2F+2\gamma Q'+2(Q\beta)'&=2F-4Q'+28(Q/\omega)'\\
 &\geq6\omega-7+7/\omega^2\geq(6-\tfrac{14}{3\sqrt3})\omega>\tfrac57 Q .
\end{align*}
This proves the first bound.

For the second bound, $\beta'/2=-7/\omega^2$ and
\[
 2a\leq\frac{13}{\omega+5}<\frac14+\frac{17}{2\omega},\qquad
 b=\frac2{\omega+5}+\frac{(\omega^2+14\omega-10)^2}{4\omega^3(\omega+5)}.
\]
Thus
\[
 4\omega^3(\omega+5)\left(\frac14+\frac{17}{2\omega}-\frac7{\omega^2}-b\right)
 =9+(\omega-1)(3\omega^2-31\omega+109)>0 .
\]
Finally, substituting $Q'=Q/\omega-(\omega^2-1)/(4\omega)$ and using
$4Q\leq20\omega-\omega^2-1$, we obtain
\begin{align*}
 &16\omega^2\left[\tfrac32F-\alpha+\tfrac12 Q'(3\gamma-\beta)
 -Q\left(\tfrac14+\tfrac{17}{2\omega}-\tfrac7{\omega^2}\right)\right]\\
 &\qquad\geq \omega^2\big((\omega-5)^2+36\big)-6\omega-28>0 .
\end{align*}
This proves \eqref{eq:pointN}.
\end{proof}

\bibliographystyle{amsplain}
\bibliography{references}

\end{document}